\documentclass[12pt]{amsart}
\usepackage[margin=1in]{geometry}
\usepackage[dvipsnames,svgnames,x11names]{xcolor}
\usepackage[hyphens]{url}
\usepackage[colorlinks=true,
            linkcolor=Maroon,
            citecolor=blue,
            urlcolor=blue,
            hypertexnames=false,
            linktocpage]{hyperref}
\usepackage{bookmark}
\usepackage{amsmath,thmtools,mathtools,amssymb}
\mathtoolsset{showonlyrefs=true}
\allowdisplaybreaks
\newcommand{\R}{\mathbb{R}}
\newcommand{\Sn}{S^{n-1}}
\newcommand{\ip}[2]{\langle #1,#2\rangle}
\newcommand{\abs}[1]{\lvert #1\rvert}

\theoremstyle{plain}
\newtheorem{theorem}{Theorem}[section]

\newtheorem{lemma}[theorem]{Lemma}
\newtheorem{corollary}[theorem]{Corollary}

\theoremstyle{definition}

\theoremstyle{remark}

\numberwithin{equation}{section}

\newcommand{\eq}[1]{\begin{equation}\begin{alignedat}{2}#1\end{alignedat}\end{equation}}

\makeatletter
\renewcommand{\subsection}{\@startsection{subsection}{2}%
  \z@{.5\linespacing\@plus.7\linespacing}{.25\linespacing}%
  {\normalfont\bfseries}}
\makeatother

\title[A Brunn--Minkowski inequality for averaged directional moments]
  {A Brunn--Minkowski inequality\\ for averaged directional moments}
\author[Y. Hu]{Yingxiang Hu}

\begin{document}
\begin{abstract}
For $0<\alpha\leq 2$ and a finite, nonzero, positive Borel measure $\eta$ on $\Sn$ ($n\geq 2$), let $W(x)=\int_{\Sn}\abs{\ip{x}{u}}^{\alpha}\,d\eta(u)$ and $J(K)=\int_K W(x)\,dx$. We prove that $J^{1/(n+\alpha)}$ is concave under Minkowski addition of origin-symmetric convex bodies in $\R^n$. Equivalently, every origin-symmetric $C^2_{+}$ convex body $K\subset\R^n$ satisfies the weighted centro-affine Poincar\'e inequality with weight $W$ and constant $n+\alpha-1$ for even functions. In particular, both inequalities hold for weights $(x^{\mathsf{T}}Ax)^{\alpha/2}$ with any nonzero symmetric positive semidefinite matrix $A$. Taking $A=I_n$ yields the Brunn--Minkowski and Poincar\'e inequalities for the $q$-th dual quermassintegrals ($n<q\leq n+2$) and their equality characterizations.
\end{abstract}

\maketitle
%\tableofcontents

\section{Introduction}

Throughout the paper, $n\geq 2$. The radial function of a convex body $K\subset\R^n$ containing the origin in its interior is $\rho_K(\omega)=\max\{r\geq 0:r\omega\in K\}$ for $\omega\in\Sn$. Let $\sigma$ denote the spherical Lebesgue measure on $\Sn$. For $q> 0$, the $q$-th dual quermassintegral (or $q$-th dual volume) of $K$, introduced by Lutwak \cite{Lut75} (see also \cite{HLYZ}), is defined by
\eq{
\label{eq:dual-vol}
\widetilde{V}_q(K)=\frac{1}{n}\int_{\Sn}\rho_K(\omega)^q\,d\sigma(\omega)=\frac{q}{n}\int_K\abs{x}^{q-n}\,dx.
}
For $q=n$, the functional $\widetilde{V}_n(K)=\abs{K}$ is the volume of $K$, and the Brunn--Minkowski inequality states that $\widetilde{V}_n^{1/n}$ is concave under Minkowski addition. For origin-symmetric convex bodies, Lutwak conjectured the concavity of $\widetilde{V}_q^{1/q}$ for the integer indices $2\leq q\leq n-1$ (see \cite[Conj. 1]{SZ}). Sadovsky and Zhang proved concavity on origin-symmetric bodies for $0<q\leq n$ and asked whether concavity extends to $q>n$ \cite[Thm. 2, Prob. 12]{SZ}.

Li, Wan, and Zhang showed that concavity fails without origin symmetry for every $q>n$, and even among origin-symmetric bodies they constructed counterexamples for every $q>n+2$ \cite[Thms. 1.3, 1.4]{LWZ26}. At $q=n+2$, concavity on origin-symmetric bodies follows from Hadwiger's inequality for the polar moment of inertia \cite[(D)]{Had56}.

For unconditional convex bodies, Hu and Ivaki \cite[Thms. 1.3, 1.4]{HI} proved the $L_0$-Brunn--Minkowski inequalities for $0<q<n$ and $L_p$-Brunn--Minkowski inequalities for $0<p<1$ and $0<q-n\leq 2p(1-p)/(2-p)$. For Minkowski addition, Li, Wan, and Zhang proved concavity for $n<q\leq n+1$, first for unconditional bodies \cite[Thm. 1.6]{LWZ26} and then for all origin-symmetric bodies \cite[Cor. 4.4]{LWZ}, with equality in $(1-t)K_0+tK_1$ ($0<t<1$) if and only if $K_1=rK_0$ for some $r> 0$. For $n=2$, Tao \cite[Thm. 1.1]{Tao26} proved concavity on origin-symmetric bodies for $0<q\leq 4$. Here we prove concavity of $\widetilde{V}_q^{1/q}$ on origin-symmetric convex bodies for all $n<q\leq n+2$, covering the remaining range $n+1<q<n+2$ for $n\geq 3$.

Let $\bar{g}$ denote the round metric on $\Sn$ with Levi--Civita connection $\bar{\nabla}$. A convex body $K\subset\R^n$ with $0\in\operatorname{int}(K)$ is of class $C^2_{+}$ if its support function $h(u)=\max_{x\in K}\ip{x}{u}$ on $\Sn$ is of class $C^2$ and $r_h=\bar{\nabla}^2h+h\bar{g}$ is positive definite. With $u\in\Sn$ denoting the outer unit normal to $\partial K$, the inverse Gauss map, the centro-affine metric, and the rescaled cone-volume measure of $K$ are
\eq{
X(u)=h(u)u+\bar{\nabla}h(u),\quad g=\frac{r_h}{h},\quad dV_K=h\det\nolimits_{\bar{g}}(r_h)\,d\sigma.
}
Let $\nabla$ denote the gradient with respect to $g$, and set $\abs{\nabla F}_g^2=g(\nabla F,\nabla F)=g^{-1}(dF,dF)$. The domain of integration, when over $\Sn$, is omitted.

Write $q=n+\alpha$ with $0<\alpha\leq 2$ in \eqref{eq:dual-vol}. By rotation invariance, $\abs{x}^{\alpha}$ is a positive multiple of $\int_{\Sn}\abs{\ip{x}{u}}^{\alpha}\,d\sigma(u)$. For every origin-symmetric $C^2_{+}$ convex body $K\subset\R^n$, every even $F\in C^1(\Sn)$, and every $u\in\Sn$, set $d\mu_u=\abs{\ip{X}{u}}^{\alpha}\,dV_K$ and $\bar{F}_u=\int F\,d\mu_u/\int d\mu_u$. Hu and Ivaki \cite[Thm. 3.20, Cor. 3.21]{HI} proved that
\eq{
(n+\alpha-1)\int(F-\bar{F}_u)^2\,d\mu_u\leq \int\abs{\nabla F}_g^2\,d\mu_u.
}
Integrating in $u$ against $\sigma$ recovers $\int\abs{\nabla F}_g^2\abs{X}^{\alpha}\,dV_K$ up to a positive constant, whereas for every $c\in\R$,
\eq{
\int(F-c)^2\,d\mu_u=\int(F-\bar{F}_u)^2\,d\mu_u+(\bar{F}_u-c)^2\mu_u(\Sn).
}
Since $\bar{F}_u$ depends on $u$, integrating against $\sigma$ does not yield the Poincar\'e inequality for $\abs{X}^{\alpha}\,dV_K$. Nevertheless, the Poincar\'e inequality with constant $n+\alpha-1$ holds not only for the weight $\abs{x}^{\alpha}$, but for every weight obtained by integrating $\abs{\ip{x}{u}}^{\alpha}$ against a finite, nonzero, positive Borel measure on $\Sn$.

\begin{theorem}\label{thm:mixture}
Let $0<\alpha\leq 2$, and let $\eta$ be a finite, nonzero, positive Borel measure on $\Sn$. Set $W(x)=\int_{\Sn}\abs{\ip{x}{u}}^{\alpha}\,d\eta(u)$ for $x\in\R^n$. For every origin-symmetric $C^2_{+}$ convex body $K\subset\R^n$ and every even $F\in C^1(\Sn)$, set
\eq{
d\mu=W(X)\,dV_K,\quad \bar{F}=\frac{\int F\,d\mu}{\int d\mu}.
}
Then
\eq{
\label{eq:xxx}
(n+\alpha-1)\int(F-\bar{F})^2\,d\mu\leq \int\abs{\nabla F}_g^2\,d\mu.
}
Equivalently, with $J(K)=\int_K W(x)\,dx$ and $q=n+\alpha$, for all origin-symmetric convex bodies $K_0,K_1\subset\R^n$ and all $0\leq t\leq 1$,
\eq{
J((1-t)K_0+tK_1)^{\frac{1}{q}}\geq (1-t)J(K_0)^{\frac{1}{q}}+tJ(K_1)^{\frac{1}{q}}.
}
\end{theorem}

\begin{corollary}\label{cor:dual}
Let $n<q\leq n+2$. For all origin-symmetric convex bodies $K_0,K_1\subset\R^n$ and all $0\leq t\leq 1$,
\eq{
\widetilde{V}_q((1-t)K_0+tK_1)^{\frac{1}{q}}\geq (1-t)\widetilde{V}_q(K_0)^{\frac{1}{q}}+t\widetilde{V}_q(K_1)^{\frac{1}{q}}.
}
Equivalently, for any origin-symmetric $C^2_{+}$ convex body $K\subset\R^n$ and even $F\in C^1(\Sn)$,
\eq{
(q-1)\int(F-\bar{F}_q)^2\abs{X}^{q-n}\,dV_K\leq \int\abs{\nabla F}_g^2\abs{X}^{q-n}\,dV_K,\quad \bar{F}_q=\frac{\int F\abs{X}^{q-n}\,dV_K}{\int\abs{X}^{q-n}\,dV_K}.
}
For $0<t<1$, equality in the Brunn--Minkowski inequality holds if and only if $K_1=rK_0$ for some $r> 0$. Equality in the Poincar\'e inequality holds if and only if $F$ is constant.
\end{corollary}

For $0<\alpha\leq 1$, applying \cite[Lem. 4.3]{LWZ} to the linear functional $x\mapsto\ip{x}{u}$ and integrating in $u$ against $\eta$ yields
\eq{
J((1-t)K_0+tK_1)\geq (1-t)J(K_0)+tJ(K_1)
}
whenever $\abs{K_0}=\abs{K_1}$. Concavity of $J^{1/(n+\alpha)}$ then follows from \cite[Prop. 2.1(ii)]{LWZ}. For $\alpha=2$, the weight is the quadratic form $W(x)=x^{\mathsf{T}}Ax$ with $A=\int_{\Sn}u\otimes u\,d\eta(u)$. When $A$ is positive definite, the change of variables $y=A^{1/2}x$ reduces concavity of $J^{1/(n+2)}$ to Hadwiger's inequality \cite[(D)]{Had56}; when $A$ is singular, the inequality follows by replacing $A$ with $A+\varepsilon I_n$ and letting $\varepsilon\to 0^{+}$. Thus the new range for general $\eta$ is $1<\alpha<2$.

In \autoref{sec:planar}, we treat the planar case of \autoref{thm:mixture} by proving that for any nonzero linear functional $\ell$ on $\R^2$ and $0<\alpha\leq 2$, the weighted centro-affine Poincar\'e inequality for $\abs{\ell(X)}^{\alpha}$ holds with the cone-volume mean $c=\int F\,dV_K/\int dV_K$ (\autoref{lem:planar}). Taking $\ell(x)=\ip{x}{u}$ and integrating in $u$ against $\eta$ yields \eqref{eq:xxx} in $\R^2$, since $c$ does not depend on $u$. By \autoref{lem:variation}, we obtain concavity of $J^{1/(2+\alpha)}$ under Minkowski addition in $\R^2$. For a weight $c_1\abs{\ell_1(x)}^{\alpha}+c_2\abs{\ell_2(x)}^{\alpha}$ ($c_1,c_2> 0$) in higher dimensions, we pass from dimension $n-1$ to dimension $n$ using Steiner symmetrization with respect to $e^{\perp}$ (where $e\in\ker\ell_1\cap\ker\ell_2$ is a unit vector) and the one-dimensional Borell--Brascamp--Lieb inequality \cite{Bor75, BL} (\autoref{lem:one-two}). To complete the proof in \autoref{sec:proof}, we assume $\int F\,d\mu=0$ and pair directions $u,v\in\Sn$ where $\int F\,d\mu_u$ and $\int F\,d\mu_v$ have opposite signs. For each pair, a positive linear combination of $\mu_u$ and $\mu_v$ makes the mean of $F$ vanish, and integrating the Poincar\'e inequalities from \autoref{lem:one-two} and \autoref{lem:variation} proves \eqref{eq:xxx}.

In \autoref{sec:matrix}, we specialize \autoref{thm:mixture} to weights $(x^{\mathsf{T}}Ax)^{\alpha/2}$ for any nonzero real symmetric positive semidefinite $n\times n$ matrix $A$ (\autoref{cor:matrix}). Taking $A=I_n$, we obtain the Brunn--Minkowski inequality for $\widetilde{V}_q$ on origin-symmetric convex bodies for $n<q\leq n+2$, along with the equality characterizations in both the Brunn--Minkowski and Poincar\'e inequalities (\autoref{cor:dual}). In Appendix \ref{sec:dual-equality}, we characterize equality for $0<q<n$ (\autoref{thm:dual-equality}), answering \cite[Prob. 9]{SZ}.

\section{Equivalence of local and global inequalities}

For ordinary volume, the concavity of $\abs{K}^{1/n}$ under Minkowski addition is equivalent to the centro-affine Poincar\'e inequality on $(\Sn,g,V_K)$ with constant $n-1$. The associated self-adjoint operator on $L^2(\Sn,V_K)$ is the Hilbert--Brunn--Minkowski operator \cite{KM}, which agrees up to a constant factor with the centro-affine Laplacian \cite{Mil25}. On weighted Riemannian manifolds with strictly locally convex boundary satisfying the $\mathrm{CD}(0,N)$ curvature-dimension condition, Kolesnikov and Milman \cite[Thm. 1.1]{KM18} proved a weighted Poincar\'e inequality on the boundary.

Suppose $W\in C(\R^n)$ is nonnegative, not identically zero, and positively homogeneous of degree $\alpha\geq 0$. Put $q=n+\alpha$, write $J(K)=\int_K W(x)\,dx$ for origin-symmetric convex bodies $K\subset\R^n$, and set $d\mu=W(X)\,dV_K$ when $K$ is of class $C^2_{+}$. Here we prove that concavity of $J^{1/q}$ under Minkowski addition is equivalent to the weighted centro-affine Poincar\'e inequality on $(\Sn,g,\mu)$ with constant $q-1$ for even functions. For measures with smooth log-concave densities, the equivalence between concavity of a positive power of the measure under Minkowski addition and the second-variation inequality on $\partial K$ appears in \cite[Lem. 3.1, Prop. 3.2]{KL21}.

\begin{lemma}\label{lem:variation}
Concavity of $J^{1/q}$ under Minkowski addition of origin-symmetric convex bodies is equivalent to
\eq{
\label{eq:local}
(q-1)\int(F-\bar{F})^2\,d\mu\leq \int\abs{\nabla F}_g^2\,d\mu,\quad \bar{F}=\frac{\int F\,d\mu}{\int d\mu},
}
for every origin-symmetric $C^2_{+}$ convex body $K\subset\R^n$ and every even $F\in C^1(\Sn)$.
\end{lemma}

\begin{proof}
For smooth positive weights, see \cite[Prop. 4.2, proof of Prop. 4.4]{HI}. Calculating the second variation in polar coordinates avoids differentiating the weight $W$ (see \cite[Lem. 2.1]{LSW20} for the first variation). For convenience, we include the detailed proof here.

First suppose that $J^{1/q}$ is concave under Minkowski addition. By $C^1(\Sn)$ approximation, we may assume $F\in C^2(\Sn)$. For $\abs{t}$ small, the function $h_t=h(1+tF)$ is the support function of an origin-symmetric $C^2_{+}$ body $K_t$. Set $J(t)=J(K_t)$ and $\rho_t=\rho_{K_t}$. Since $h_t$ is affine in $t$, the function $t\mapsto J(t)^{1/q}$ is concave. In polar coordinates, by homogeneity of $W$,
\eq{
qJ(t)=\int_{\Sn}W(\omega)\rho_t(\omega)^q\,d\sigma(\omega).
}

We compute the first two $t$-derivatives of $\rho_t(\omega)^q$ at a fixed $\omega\in\Sn$. Let $u_t\in\Sn$ be the outer unit normal at $\rho_t(\omega)\omega=X_t(u_t)$, where
\eq{
X_t(u)=h_t(u)u+\bar{\nabla}h_t(u).
}
Since $K_t$ is of class $C^2_{+}$, the map $u\mapsto X_t(u)/\abs{X_t(u)}$ is a $C^1$ diffeomorphism of $\Sn$. By the inverse function theorem, $u_t$ is of class $C^1$ in $(t,\omega)$. Put $F_t=hF/h_t$, and let $\nabla_t$ denote the gradient with respect to $g_t=r_{h_t}/h_t$.

Taking the inner product of $\rho_t\omega=X_t(u_t)$ and its $t$-derivative with $u_t$, we have
\eq{
\rho_t\ip{\omega}{u_t}=h_t(u_t),\quad \dot{\rho}_t\ip{\omega}{u_t}=(hF)(u_t),\quad \frac{\dot{\rho}_t}{\rho_t}=F_t(u_t).
}
Hence $F_t(u_t)X_t(u_t)=\dot{\rho}_t\omega=\frac{d}{dt}X_t(u_t)$, that is,
\eq{
(hF)(u_t)u_t+F_t(u_t)\bar{\nabla}h_t(u_t)&=(hF)(u_t)u_t+\bar{\nabla}(hF)(u_t)+dX_t(\dot{u}_t),\\
dX_t(\dot{u}_t)&=F_t(u_t)\bar{\nabla}h_t(u_t)-\bar{\nabla}(hF)(u_t)=-h_t(u_t)\bar{\nabla}F_t(u_t).
}
Since $\ip{dX_t(\dot{u}_t)}{z}=r_{h_t}(\dot{u}_t,z)$ for $z\in T_{u_t}\Sn$, we have $r_{h_t}(\dot{u}_t,z)=-h_t(u_t)\,dF_t(z)$, and thus 
\eq{
\dot{u}_t=-\nabla_t F_t(u_t).
}

Next we differentiate $\rho_t^q$ with respect to $t$. Since $\partial_t F_t=-F_t^2$, we obtain
\eq{
\frac{1}{q}\frac{d}{dt}\rho_t^q&=\rho_t^q F_t(u_t),\\
\frac{1}{q}\frac{d^2}{dt^2}\rho_t^q&=\rho_t^q\bigl((q-1)F_t^2-\abs{\nabla_t F_t}_{g_t}^2\bigr)(u_t).
}
Note that under the diffeomorphism $u\mapsto\omega=X(u)/\abs{X(u)}$, the pushforward of $V_K$ is $\rho_0^n\,d\sigma(\omega)$, and the pushforward of $\mu$ is $W(\omega)\rho_0^q\,d\sigma(\omega)$. Hence
\eq{
\label{eq:variations}
qJ(0)=\int d\mu,\quad J'(0)=\int F\,d\mu,\quad J''(0)=\int\bigl((q-1)F^2-\abs{\nabla F}_g^2\bigr)\,d\mu.
}

Since $J(0)> 0$, differentiating $J^{1/q}$ twice at $t=0$ and substituting \eqref{eq:variations} yields
\eq{
\label{eq:power-variation}
qJ(0)^{1-\frac{1}{q}}(J^{\frac{1}{q}})''(0)=(q-1)\int(F-\bar{F})^2\,d\mu-\int\abs{\nabla F}_g^2\,d\mu.
}
Since $t\mapsto J(t)^{1/q}$ is concave, we have $(J^{1/q})''(0)\leq 0$, and \eqref{eq:local} holds.

Conversely, assume \eqref{eq:local}, and let $K_0,K_1$ be origin-symmetric $C^2_{+}$ convex bodies with support functions $h_0,h_1$. For $0\leq t\leq 1$, the Minkowski combination $K_t=(1-t)K_0+tK_1$ has support function $h_t=(1-t)h_0+th_1$ and is again of class $C^2_{+}$. For $0<t<1$, put $F_t=(h_1-h_0)/h_t$. Then $h_{t+s}=h_t(1+sF_t)$. By \eqref{eq:power-variation} and \eqref{eq:local} at $K_t$ with $F_t$, we have $(J^{1/q})''(t)\leq 0$. Hence $t\mapsto J(K_t)^{1/q}$ is concave on $[0,1]$.

For arbitrary origin-symmetric convex bodies $K_0,K_1$, the claim follows by approximation.
\end{proof}

\section{The planar inequality with cone-volume mean}
\label{sec:planar}

The key step in proving \autoref{thm:mixture} is showing that for any nonzero linear functional $\ell$ on $\R^2$ and $0<\alpha\leq 2$, the weighted centro-affine Poincar\'e inequality for $\abs{\ell(X)}^{\alpha}$ holds with the cone-volume mean, \emph{independently} of $\ell$.

\begin{lemma}[Key Lemma]\label{lem:planar}
Let $K\subset\R^2$ be an origin-symmetric $C^2_{+}$ convex body, $0<\alpha\leq 2$, and let $\ell$ be a nonzero linear functional on $\R^2$. For every even $F\in C^1(S^1)$,
\eq{
\label{eq:common}
(1+\alpha)\int(F-c)^2\abs{\ell(X)}^{\alpha}\,dV_K\leq \int\abs{\nabla F}_g^2\abs{\ell(X)}^{\alpha}\,dV_K,\quad c=\frac{\int F\,dV_K}{\int dV_K}.
}
\end{lemma}

\begin{proof}
Approximating $F$ in $C^1(S^1)$ by smooth even functions, we may assume that $F$ is smooth. Moreover, rotating coordinates and scaling $\ell$ by a positive constant, we assume $\ell(x,y)=x$. Write $J_{\alpha}(L)=\int_L\abs{x}^{\alpha}\,dx\,dy$ for convex bodies $L\subset\R^2$.

Let $L_0,L_1\subset\R^2$ be origin-symmetric convex bodies with $\abs{L_0}=\abs{L_1}=4A> 0$, and set $L_{\frac{1}{2}}=\frac{1}{2}(L_0+L_1)$. We claim that
\eq{
\label{eq:midpoint}
J_{\alpha}(L_{\frac{1}{2}})\geq \frac{J_{\alpha}(L_0)+J_{\alpha}(L_1)}{2}.
}
To reduce to bodies symmetric with respect to both coordinate axes, we apply Steiner symmetrization with respect to the $x$-axis. For an origin-symmetric convex body $L\subset\R^2$ with projection $[-r_L,r_L]$ onto the $x$-axis, set $I_L(x)=\{y\in\R:(x,y)\in L\}$ and write $2v_L(x)$ for its length. By convexity, compactness, and origin symmetry of $L$, the function $v_L$ is concave, upper semicontinuous, and even on $[-r_L,r_L]$. Hence the Steiner symmetral
\eq{
S(L)=\{(x,y)\in[-r_L,r_L]\times\R:\abs{y}\leq v_L(x)\}
}
is a convex body symmetric with respect to both coordinate axes, and by Tonelli's theorem we have $\abs{S(L)}=\abs{L}$ and $J_{\alpha}(S(L))=J_{\alpha}(L)$. Moreover, for any $(x_0,y_0)\in S(L_0)$ and $(x_1,y_1)\in S(L_1)$, we have $\frac{1}{2}(I_{L_0}(x_0)+I_{L_1}(x_1))\subset I_{L_{\frac{1}{2}}}((x_0+x_1)/2)$. Comparing lengths yields
\eq{
\frac{1}{2}\abs{y_0+y_1}\leq \frac{v_{L_0}(x_0)+v_{L_1}(x_1)}{2}\leq v_{L_{\frac{1}{2}}}\!\left(\frac{x_0+x_1}{2}\right).
}
Thus $\frac{1}{2}(S(L_0)+S(L_1))\subset S(L_{\frac{1}{2}})$, and by monotonicity of $J_{\alpha}$ we have
\eq{
J_{\alpha}(L_{\frac{1}{2}})=J_{\alpha}(S(L_{\frac{1}{2}}))\geq J_{\alpha}\!\left(\frac{S(L_0)+S(L_1)}{2}\right).
}
Replacing $L_0$ and $L_1$ by $S(L_0)$ and $S(L_1)$, we may assume that $L_0$ and $L_1$ are symmetric with respect to both coordinate axes.

Now we slice $L_0,L_1,L_{\frac{1}{2}}$ horizontally. For $i\in\{0,1,\frac{1}{2}\}$, let $H_i=\max_{(x,y)\in L_i}y> 0$, noting that $H_{\frac{1}{2}}=\frac{1}{2}(H_0+H_1)$. For $y\in[0,H_i]$, the horizontal section $\{x\in\R:(x,y)\in L_i\}$ is $[-w_i(y),w_i(y)]$, where $w_i(y)=\max\{x\geq 0:(x,y)\in L_i\}$. Since $\abs{L_i}> 0$, we have $w_i(0)> 0$, and by convexity of $L_i$ the function $w_i$ is positive, concave, and in particular continuous on $(0,H_i)$. By Tonelli's theorem and symmetry, $\int_0^{H_i}w_i(y)\,dy=A$ for $i=0,1$, while for $i\in\{0,1,\frac{1}{2}\}$,
\eq{
\frac{\alpha+1}{4}J_{\alpha}(L_i)=\int_0^{H_i}w_i(y)^{\alpha+1}\,dy.
}

\noindent\textbf{Claim.} For $i=0,1$, let $y_i(u)\in(0,H_i)$ be uniquely determined by $\int_0^{y_i(u)}w_i(\tau)\,d\tau=u$ for $0<u<A$. Put $a=w_0\circ y_0$ and $b=w_1\circ y_1$. Then
\eq{
\label{eq:transport}
\frac{\alpha+1}{4}J_{\alpha}(L_0)&=\int_0^A a^{\alpha}\,du,\quad \frac{\alpha+1}{4}J_{\alpha}(L_1)=\int_0^A b^{\alpha}\,du,\\
\frac{\alpha+1}{4}J_{\alpha}(L_{\frac{1}{2}})&\geq \int_0^A\frac{1}{ab}\left(\frac{a+b}{2}\right)^{\alpha+2}\,du.
}

\noindent\emph{Proof of the claim.} Since $w_i$ is positive and continuous on $(0,H_i)$, the map $y\mapsto\int_0^y w_i(\tau)\,d\tau$ is a $C^1$ diffeomorphism from $(0,H_i)$ onto $(0,A)$. Its inverse satisfies $y_i'(u)=1/w_i(y_i(u))$, with $y_i(u)\to 0$ as $u\to 0^{+}$ and $y_i(u)\to H_i$ as $u\to A^{-}$. Changing variables via $y=y_i(u)$, the first two identities in \eqref{eq:transport} follow.

For $0<u<A$, set $y_{\frac{1}{2}}(u)=\frac{1}{2}(y_0(u)+y_1(u))$. Then we have $y_{\frac{1}{2}}'=(a+b)/(2ab)$, with $y_{\frac{1}{2}}(u)\to 0$ as $u\to 0^{+}$ and $y_{\frac{1}{2}}(u)\to \frac{1}{2}(H_0+H_1)=H_{\frac{1}{2}}$ as $u\to A^{-}$. Hence $y_{\frac{1}{2}}$ is a $C^1$ diffeomorphism from $(0,A)$ onto $(0,H_{\frac{1}{2}})$. By definition of $w_0$ and $w_1$, the points $(a(u),y_0(u))\in L_0$ and $(b(u),y_1(u))\in L_1$ have midpoint 
\eq{
\bigl((a(u)+b(u))/2,y_{\frac{1}{2}}(u)\bigr)\in L_{\frac{1}{2}},
} 
and thus $w_{\frac{1}{2}}(y_{\frac{1}{2}}(u))\geq (a(u)+b(u))/2$. Changing variables $y=y_{\frac{1}{2}}(u)$, we obtain
\eq{
\frac{\alpha+1}{4}J_{\alpha}(L_{\frac{1}{2}})&=\int_0^A w_{\frac{1}{2}}(y_{\frac{1}{2}}(u))^{\alpha+1}y_{\frac{1}{2}}'(u)\,du\\
&\geq \int_0^A\left(\frac{a+b}{2}\right)^{\alpha+1}\frac{a+b}{2ab}\,du\\
&=\int_0^A\frac{1}{ab}\left(\frac{a+b}{2}\right)^{\alpha+2}\,du.
}

On the other hand, by $0<\alpha\leq 2$ we have
\eq{
\frac{a^{\alpha}+b^{\alpha}}{2}\leq \left(\frac{a^2+b^2}{2}\right)^{\alpha/2}\leq (ab)^{-\alpha/2}\left(\frac{a+b}{2}\right)^{2\alpha}\leq \frac{1}{ab}\left(\frac{a+b}{2}\right)^{\alpha+2}.
}
In view of \eqref{eq:transport}, integrating over $(0,A)$ yields \eqref{eq:midpoint}.

To deduce \eqref{eq:common} from \eqref{eq:midpoint}, let $K_t\subset\R^2$ ($\abs{t}$ small) be the origin-symmetric $C^2_{+}$ convex body with support function $h_t=h(1+t(F-c))$, and write $V(t)=\abs{K_t}$ and $J(t)=J_{\alpha}(K_t)$. By \eqref{eq:variations}, we have $V'(0)=\int(F-c)\,dV_K=0$ and
\eq{
J''(0)=\int\bigl((1+\alpha)(F-c)^2-\abs{\nabla F}_g^2\bigr)\abs{\ell(X)}^{\alpha}\,dV_K.
}
In the angular coordinate $\vartheta$ on $S^1$, the area of $K_t$ is
\eq{
V(t)=\frac{1}{2}\int_0^{2\pi}h_t(\vartheta)\bigl(h_t''(\vartheta)+h_t(\vartheta)\bigr)\,d\vartheta.
}
Since $h_t$ is affine in $t$, the area $V(t)$ is a polynomial in $t$ of degree at most two, and $V'(0)=0$ forces $V(t)=V(-t)$. Moreover, since $(h_t+h_{-t})/2=h$, we have $(K_t+K_{-t})/2=K$. Applying \eqref{eq:midpoint} to $K_t$ and $K_{-t}$, we obtain
\eq{
J(t)+J(-t)\leq 2J(0).
}
It follows that $J''(0)\leq 0$.
\end{proof}

Since $c$ does not depend on $\ell$, integrating \eqref{eq:common} with $\ell(x)=\ip{x}{u}$ in $u$ against $\eta$ yields
\eq{
(1+\alpha)\int(F-c)^2\,d\mu\leq \int\abs{\nabla F}_g^2\,d\mu.
}
Since $\bar{F}$ minimizes $a\mapsto\int(F-a)^2\,d\mu$ over $a\in\R$, we obtain \eqref{eq:xxx} for $n=2$. By \autoref{lem:variation}, the functional $J^{1/(2+\alpha)}$ is concave under Minkowski addition of origin-symmetric convex bodies.

\section{Higher dimensions}
\label{sec:proof}

We first prove the Brunn--Minkowski inequality in every dimension $n\geq 2$ for weights of the form $\abs{\ell(x)}^{\alpha}$ and $c_1\abs{\ell_1(x)}^{\alpha}+c_2\abs{\ell_2(x)}^{\alpha}$, and then apply the resulting Poincar\'e inequalities from \autoref{lem:variation} to prove \autoref{thm:mixture}.

\begin{lemma}\label{lem:one-two}
Let $K_0,K_1\subset\R^n$ be origin-symmetric convex bodies, and for $0\leq t\leq 1$, set $K_t=(1-t)K_0+tK_1$.
\begin{enumerate}
\item For every $\alpha> 0$ and every nonzero linear functional $\ell$ on $\R^n$, the functional $J(K)=\int_K\abs{\ell(x)}^{\alpha}\,dx$ satisfies
\eq{
J(K_t)^{1/(n+\alpha)}\geq (1-t)J(K_0)^{1/(n+\alpha)}+tJ(K_1)^{1/(n+\alpha)}.
}
\item For every $0<\alpha\leq 2$, any $c_1,c_2> 0$, and any nonzero linear functionals $\ell_1,\ell_2$ on $\R^n$, the functional $J(K)=\int_K\bigl(c_1\abs{\ell_1(x)}^{\alpha}+c_2\abs{\ell_2(x)}^{\alpha}\bigr)\,dx$ satisfies
\eq{
J(K_t)^{1/(n+\alpha)}\geq (1-t)J(K_0)^{1/(n+\alpha)}+tJ(K_1)^{1/(n+\alpha)}.
}
\end{enumerate}
\end{lemma}

\begin{proof}
Since both inequalities are trivial for $t\in\{0,1\}$, we may assume $0<t<1$.

For $i\in\{0,1,t\}$, define $f_i(x)=\ell(x)^{\alpha}$ on $K_i\cap\{\ell> 0\}$ and $f_i(x)=0$ elsewhere. Since $K_t=(1-t)K_0+tK_1$ and $\ell$ is linear, whenever $f_0(x_0)f_1(x_1)> 0$ we have
\eq{
f_t((1-t)x_0+tx_1)^{1/\alpha}=(1-t)f_0(x_0)^{1/\alpha}+tf_1(x_1)^{1/\alpha}.
}
Applying the Borell--Brascamp--Lieb inequality \cite{Bor75, BL} in $\R^n$, we obtain
\eq{
\left(\int_{\R^n}f_t\,dx\right)^{1/(n+\alpha)}\geq (1-t)\left(\int_{\R^n}f_0\,dx\right)^{1/(n+\alpha)}+t\left(\int_{\R^n}f_1\,dx\right)^{1/(n+\alpha)}.
}
By origin symmetry of $K_i$, we have $\int_{\R^n}f_i\,dx=J(K_i)/2$, and part (1) follows.

Next, we prove part (2) by induction on $n$. For $n=2$, write $\ell_i(x)=r_i\ip{x}{u_i}$ with $r_i> 0$ and $u_i\in S^1$. By the planar case of \autoref{thm:mixture} proved in \autoref{sec:planar}, with $\eta=c_1r_1^{\alpha}\delta_{u_1}+c_2r_2^{\alpha}\delta_{u_2}$, part (2) holds. Now suppose that $n\geq 3$ and part (2) holds in dimension $n-1$. Choose a unit vector $e\in\ker\ell_1\cap\ker\ell_2$, and let $S_eK$ denote the Steiner symmetral of $K$ with respect to $e^{\perp}$, obtained by translating each chord of $K$ parallel to $e$ to be symmetric about $e^{\perp}$. Since $\ell_i(x+se)=\ell_i(x)$ for $i=1,2$, integrating along the chords implies $J(S_eK)=J(K)$. Campi and Gronchi \cite[(11)]{CG02} used the same observation for the weight $\abs{\ip{x}{v}}^p$ with $v\perp e$ and $p\geq 1$. As in the proof of \autoref{lem:planar},
\eq{
\label{eq:steiner-inc}
(1-t)S_eK_0+tS_eK_1\subset S_eK_t.
}

Write $W(y)=c_1\abs{\ell_1(y)}^{\alpha}+c_2\abs{\ell_2(y)}^{\alpha}$. For $i\in\{0,1,t\}$ and $s\in\R$, set
\eq{
A_i(s)=\{y\in e^{\perp}:y+se\in S_eK_i\},\quad g_i(s)=\int_{A_i(s)}W(y)\,dy.
}
Since $S_eK_i$ is origin-symmetric and invariant under reflection across $e^{\perp}$, each nonempty section $A_i(s)$ is origin-symmetric in $e^{\perp}$. By \eqref{eq:steiner-inc}, we have
\eq{
(1-t)A_0(s_0)+tA_1(s_1)\subset A_t((1-t)s_0+ts_1).
}
Moreover, whenever $g_0(s_0)g_1(s_1)> 0$, both $A_0(s_0)$ and $A_1(s_1)$ have nonempty interior in $e^{\perp}$. Now applying the induction hypothesis on $e^{\perp}$ to $A_0(s_0),A_1(s_1)$, we obtain
\eq{
g_t((1-t)s_0+ts_1)^{1/p}\geq (1-t)g_0(s_0)^{1/p}+tg_1(s_1)^{1/p},\quad p:=n-1+\alpha.
}
By Fubini's theorem, $\int_{\R}g_i(s)\,ds=J(S_eK_i)=J(K_i)$. Therefore, the Borell--Brascamp--Lieb inequality \cite{Bor75, BL} yields
\eq{
J(K_t)^{1/(n+\alpha)}\geq (1-t)J(K_0)^{1/(n+\alpha)}+tJ(K_1)^{1/(n+\alpha)}.
}
\end{proof}

\begin{proof}[Proof of \autoref{thm:mixture}]
Set $q=n+\alpha$. Subtracting $\bar{F}$ from $F$, we may assume that $\int F\,d\mu=0$. For $u\in\Sn$, let $d\mu_u=\abs{\ip{X}{u}}^{\alpha}\,dV_K$ and set
\eq{
a(u)=\int F\,d\mu_u,\quad b(u)=\int\bigl(\abs{\nabla F}_g^2-(q-1)F^2\bigr)\,d\mu_u.
}
By Fubini's theorem, $\int_{\Sn}a\,d\eta=0$, and \eqref{eq:xxx} is equivalent to $\int_{\Sn}b\,d\eta\geq 0$.

Let $P=\{a> 0\}$ and $N=\{a< 0\}$. Fix $u\in P$ and $v\in N$, and set
\eq{
W_{u,v}(x)=-a(v)\abs{\ip{x}{u}}^{\alpha}+a(u)\abs{\ip{x}{v}}^{\alpha},\quad d\nu=W_{u,v}(X)\,dV_K.
}
Then $d\nu=-a(v)\,d\mu_u+a(u)\,d\mu_v$, and $\int F\,d\nu=-a(v)a(u)+a(u)a(v)=0$. By part (2) of \autoref{lem:one-two}, \autoref{lem:variation}, and \eqref{eq:local} with measure $\nu$, we have
\eq{
0\leq \int\bigl(\abs{\nabla F}_g^2-(q-1)F^2\bigr)\,d\nu=-a(v)b(u)+a(u)b(v).
}

Set $A=\int_P a\,d\eta=\int_N(-a)\,d\eta$. Integrating over $P\times N$ and applying Fubini's theorem, we obtain
\eq{
0&\leq \int_{P\times N}\bigl(-a(v)b(u)+a(u)b(v)\bigr)\,d\eta(u)\,d\eta(v)\\
&=\left(\int_N(-a)\,d\eta\right)\left(\int_P b\,d\eta\right)+\left(\int_P a\,d\eta\right)\left(\int_N b\,d\eta\right)=A\int_{P\cup N}b\,d\eta.
}
If $A> 0$, dividing by $A$ implies $\int_{P\cup N}b\,d\eta\geq 0$; if $A=0$, then $\int_{\Sn}\abs{a}\,d\eta=2A=0$, and $\eta(P\cup N)=0$. In either case, $\int_{P\cup N}b\,d\eta\geq 0$. For every $u\in\{a=0\}$, the function $F$ has mean zero with respect to $\mu_u$, and by part (1) of \autoref{lem:one-two} and \autoref{lem:variation} we have $b(u)\geq 0$. We conclude that $\int_{\Sn}b\,d\eta\geq 0$, and \eqref{eq:xxx} holds. By \autoref{lem:variation}, the functional $J^{1/q}$ is concave under Minkowski addition.
\end{proof}

\section{Dual quermassintegrals}
\label{sec:matrix}

In this section, we apply \autoref{thm:mixture} to weights of the form $(x^{\mathsf{T}}Ax)^{\alpha/2}$ and deduce the Brunn--Minkowski inequality for dual quermassintegrals.

\begin{corollary}\label{cor:matrix}
Let $0<\alpha\leq 2$, and let $A$ be a nonzero symmetric positive semidefinite $n\times n$ matrix. For every origin-symmetric $C^2_{+}$ convex body $K\subset\R^n$, set $d\mu_A=(X^{\mathsf{T}}AX)^{\alpha/2}\,dV_K$. Then for every even $F\in C^1(\Sn)$,
\eq{
\label{eq:matrix}
(n+\alpha-1)\int(F-\bar{F}_A)^2\,d\mu_A\leq \int\abs{\nabla F}_g^2\,d\mu_A,\quad \bar{F}_A=\frac{\int F\,d\mu_A}{\int d\mu_A}.
}
Moreover, with $J_A(K)=\int_K(x^{\mathsf{T}}Ax)^{\alpha/2}\,dx$ and $q=n+\alpha$, for all origin-symmetric convex bodies $K_0,K_1\subset\R^n$ and all $0\leq t\leq 1$:
\eq{
J_A((1-t)K_0+tK_1)^{\frac{1}{q}}\geq (1-t)J_A(K_0)^{\frac{1}{q}}+tJ_A(K_1)^{\frac{1}{q}}.
}
\end{corollary}

\begin{proof}
Let $T=A^{1/2}$ be the symmetric positive semidefinite square root of $A$, and let $\omega$ be the uniform probability measure on $\Sn$. By rotation invariance and homogeneity, for every $y\in\R^n$ we have
\eq{
\label{eq:sphere-avg}
\int_{\Sn}\abs{\ip{y}{u}}^{\alpha}\,d\omega(u)=c_{n,\alpha}\abs{y}^{\alpha},\quad c_{n,\alpha}=\int_{\Sn}\abs{\ip{e_1}{u}}^{\alpha}\,d\omega(u)> 0,
}
where $e_1$ is the first standard basis vector in $\R^n$.

Set $D=\{u\in\Sn:Tu\neq 0\}$, and let $\eta_{A,\alpha}$ be the pushforward under $u\mapsto Tu/\abs{Tu}$ of $c_{n,\alpha}^{-1}\abs{Tu}^{\alpha}\,d\omega(u)$ restricted to $D$. Noting that $Tu=0$ on $\Sn\setminus D$, we change variables and apply \eqref{eq:sphere-avg} with $y=Tx$ to obtain
\eq{
\int_{\Sn}\abs{\ip{x}{v}}^{\alpha}\,d\eta_{A,\alpha}(v)=\frac{1}{c_{n,\alpha}}\int_D\abs{\ip{x}{Tu}}^{\alpha}\,d\omega(u)=\abs{Tx}^{\alpha}=(x^{\mathsf{T}}Ax)^{\alpha/2}.
}
Applying \autoref{thm:mixture} with $\eta=\eta_{A,\alpha}$ yields both inequalities.
\end{proof}

\begin{proof}[Proof of \autoref{cor:dual}]
The Poincar\'e inequality is \eqref{eq:matrix} with $A=I_n$ and $\alpha=q-n$, and the Brunn--Minkowski inequality follows from \autoref{cor:matrix} and \eqref{eq:dual-vol}. To characterize equality, write
\eq{
J(L)=\int_L\abs{x}^{\alpha}\,dx,\quad J_u(L)=\int_L\abs{\ip{x}{u}}^{\alpha}\,dx,\quad u\in\Sn.
}
With $\omega$ and $c_{n,\alpha}$ as in \eqref{eq:sphere-avg}, Tonelli's theorem yields
\eq{
\label{eq:spherical-J}
\int_{\Sn}J_u(L)\,d\omega(u)=c_{n,\alpha}J(L).
}

Suppose equality holds in the Brunn--Minkowski inequality for some $0<t<1$, and set $K_t=(1-t)K_0+tK_1$. With $r_i=J(K_i)^{1/q}$ for $i=0,1$ and $\tilde{t}=tr_1/((1-t)r_0+tr_1)$, we have
\eq{
(1-\tilde{t})r_0^{-1}K_0+\tilde{t}r_1^{-1}K_1=\frac{K_t}{(1-t)r_0+tr_1}.
}
By $q$-homogeneity of $J$, replacing $(K_0,K_1,t)$ by $(r_0^{-1}K_0,r_1^{-1}K_1,\tilde{t})$ allows us to assume that
\eq{
\label{eq:J-norm}
J(K_0)=J(K_1)=J(K_t)=1.
}

For $u\in\Sn$ and $s\geq 0$, consider the measure $\eta=c_{n,\alpha}^{-1}\omega+s\delta_u$ and the associated functional $J+sJ_u$. By \autoref{thm:mixture}, we have
\eq{
\bigl(J(K_t)+sJ_u(K_t)\bigr)^{\frac{1}{q}}\geq (1-t)\bigl(J(K_0)+sJ_u(K_0)\bigr)^{\frac{1}{q}}+t\bigl(J(K_1)+sJ_u(K_1)\bigr)^{\frac{1}{q}}.
}
In view of \eqref{eq:J-norm}, equality holds at $s=0$. Differentiating from the right at $s=0$, we obtain
\eq{
\label{eq:Ju-ineq}
J_u(K_t)\geq (1-t)J_u(K_0)+tJ_u(K_1).
}
By \eqref{eq:spherical-J} and \eqref{eq:J-norm}, the continuous nonnegative difference $J_u(K_t)-(1-t)J_u(K_0)-tJ_u(K_1)$ has zero spherical mean, and thus equality holds in \eqref{eq:Ju-ineq} for every $u\in\Sn$. Moreover, the function $u\mapsto J_u(K_0)-J_u(K_1)$ is continuous with zero spherical mean on $\Sn$. Choosing $u\in\Sn$ with $J_u(K_0)=J_u(K_1)$, we have
\eq{
\label{eq:Ju-eq}
J_u(K_0)=J_u(K_1)=J_u(K_t).
}

For $i\in\{0,1,t\}$, define $f_i(x)=\mathbf{1}_{K_i}(x)\max\{\ip{x}{u},0\}^{\alpha}$. By origin symmetry and \eqref{eq:Ju-eq}, the three integrals
\eq{
\int_{\R^n}f_i\,dx=\frac{1}{2}J_u(K_i)
}
are equal and positive. Moreover, by the weighted arithmetic--geometric mean inequality,
\eq{
f_t((1-t)x+ty)\geq f_0(x)^{1-t}f_1(y)^t,\quad x,y\in\R^n.
}
By the equality case of the Pr\'ekopa--Leindler inequality \cite[Thm. 12]{Dub77}, there exists $v\in\R^n$ such that $f_1(x)=f_0(x-v)$ for almost every $x\in\R^n$. For $i=0,1$, put
\eq{
K_i^{+}=\{x\in K_i:\ip{x}{u}\geq 0\}.
}
Since $0\in\operatorname{int}(K_i)$, the support of $f_i$ is $K_i^{+}$. Hence $K_1^{+}=K_0^{+}+v$, $\ip{v}{u}=0$ and
\eq{
K_1\cap u^{\perp}=(K_0\cap u^{\perp})+v.
}
This implies that $K_1^{+}=K_0^{+}$. Now reflecting across the origin, and undoing the rescaling yields $K_1=(r_1/r_0)K_0$. Conversely, dilates realize equality by homogeneity.

Now suppose equality holds in the Poincar\'e inequality. Write $d\mu=\abs{X}^{\alpha}\,dV_K$. Subtracting $\bar{F}_q$ from $F$, we may assume $\int F\,d\mu=0$. For $u\in\Sn$, set $d\mu_u=\abs{\ip{X}{u}}^{\alpha}\,dV_K$ and
\eq{
a(u)=\int F\,d\mu_u,\quad b(u)=\int\bigl(\abs{\nabla F}_g^2-(q-1)F^2\bigr)\,d\mu_u.
}
Note that for $s>0$, applying \eqref{eq:xxx} to $\mu+s\mu_u$ implies that
\eq{
0\leq sb(u)+(q-1)\frac{s^2a(u)^2}{\mu(\Sn)+s\mu_u(\Sn)}.
}
In particular, $b\geq 0$. On the other hand, in view of \eqref{eq:sphere-avg} and $\int F\,d\mu=0$, $b\equiv 0$ and there exists $e\in\Sn$ with $a(e)=0$. Hence, in \eqref{eq:xxx} equality holds for both $\mu$ and $\mu_e$ at $F$.

For any even $G\in C^1(\Sn)$, differentiating (the equality of) \eqref{eq:xxx} along $F+tG$ at $t=0$ yields
\eq{
\label{eq:el-dual}
\int g(\nabla F,\nabla G)\,d\mu=(q-1)\int FG\,d\mu,\quad \int g(\nabla F,\nabla G)\,d\mu_e=(q-1)\int FG\,d\mu_e.
}
Set $Y=X/\abs{X}$ and $\varphi=\ip{Y}{e}$. Since $Y$ is an odd $C^1$ diffeomorphism of $\Sn$, the open set $\{\varphi\neq 0\}$ is dense in $\Sn$. Moreover, $d\mu_e=\abs{\varphi}^{\alpha}\,d\mu$. If $G\in C^1(\Sn)$ is even with $\operatorname{supp}G\subset\{\varphi\neq 0\}$, then $\abs{\varphi}^{\alpha}G$ is even and belongs to $C^1(\Sn)$. By \eqref{eq:el-dual},
\eq{
0&=\int g\bigl(\nabla F,\nabla(\abs{\varphi}^{\alpha}G)\bigr)\,d\mu-(q-1)\int F\abs{\varphi}^{\alpha}G\,d\mu\\
&=\int g(\nabla F,\nabla G)\,d\mu_e+\alpha\int G\abs{\varphi}^{\alpha-2}\varphi\,g(\nabla F,\nabla\varphi)\,d\mu-(q-1)\int FG\,d\mu_e\\
&=\alpha\int G\abs{\varphi}^{\alpha-2}\varphi\,g(\nabla F,\nabla\varphi)\,d\mu.
}
Since $\varphi\,g(\nabla F,\nabla\varphi)$ is even, varying $G$ on $\{\varphi\neq 0\}$ and passing to $\Sn$ by continuity yields
\eq{
\label{eq:orth-phi}
g(\nabla F,\nabla\varphi)=0\quad\text{on }\Sn.
}

For any $\varepsilon> 0$, at any extremum of $F+\varepsilon\varphi$ we have $\nabla F=-\varepsilon\nabla\varphi$. By \eqref{eq:orth-phi},
\eq{
-\varepsilon\abs{\nabla\varphi}_g^2=g(\nabla F,\nabla\varphi)=0,
}
and thus $\nabla\varphi=0$. The only critical points of $\varphi$ are the two antipodal points $u_{\pm}$ with $Y(u_{\pm})=\pm e$, where $(F+\varepsilon\varphi)(u_{\pm})=F(u_{+})\pm\varepsilon$. Hence $\max_{\Sn}(F+\varepsilon\varphi)-\min_{\Sn}(F+\varepsilon\varphi)=2\varepsilon$. Letting $\varepsilon\to 0^{+}$, we conclude that $F$ is constant. Conversely, equality holds whenever $F$ is constant.
\end{proof}

\appendix
\section{Equality for dual quermassintegrals when \texorpdfstring{$0<q<n$}{0 < q < n}}\label{sec:dual-equality}

For $0<q\leq n$ and origin-symmetric convex bodies $K,L\subset\R^n$, Sadovsky and Zhang \cite[Thm. 2]{SZ} proved that
\eq{
\label{eq:appendix-dual-bm}
\widetilde{V}_q(K+L)^{\frac{1}{q}}\geq \widetilde{V}_q(K)^{\frac{1}{q}}+\widetilde{V}_q(L)^{\frac{1}{q}}.
}
For $0<q\leq 1$, Xi and Zhang \cite[Thm. A]{XZ22} proved \eqref{eq:appendix-dual-bm} for arbitrary convex bodies containing the origin in their interiors, with equality if and only if $L=rK$ for some $r> 0$. At $q=n$, by the classical Brunn--Minkowski inequality, equality for origin-symmetric bodies holds if and only if $L=rK$ for some $r> 0$. For $1<q<n$, Sadovsky and Zhang \cite[Prob. 9]{SZ} asked whether equality in \eqref{eq:appendix-dual-bm} implies that $L$ is a dilate of $K$. For bodies unconditional with respect to a common orthonormal basis, Hu and Ivaki \cite[Thm. 1.3]{HI} proved the $L_0$-Brunn--Minkowski inequality for $0<q<n$, with equality precisely for dilates. For $n=2$, Tao \cite[Prop. 4.1]{Tao26} characterized equality in \eqref{eq:appendix-dual-bm} for origin-symmetric bodies.

\begin{theorem}\label{thm:dual-equality}
Let $0<q<n$, let $K_0,K_1\subset\R^n$ be origin-symmetric convex bodies, and let $0<t<1$. Then
\eq{
\widetilde{V}_q((1-t)K_0+tK_1)^{\frac{1}{q}}=(1-t)\widetilde{V}_q(K_0)^{\frac{1}{q}}+t\widetilde{V}_q(K_1)^{\frac{1}{q}}
}
if and only if $K_1=rK_0$ for some $r> 0$.
\end{theorem}

\begin{proof}
Suppose equality holds, and set $K_t=(1-t)K_0+tK_1$. As in the proof of \autoref{cor:dual}, we may assume that $\widetilde{V}_q(K_0)=\widetilde{V}_q(K_1)=\widetilde{V}_q(K_t)$. Since $0\in\operatorname{int}(K_0\cap K_1)$, a common dilation lets us also assume that the Euclidean unit ball $B$ lies in $K_0\cap K_1$, and in particular $B\subset K_t$.

For $0\leq \varepsilon\leq (n-q)/q$, define $w_{\varepsilon}:[0,\infty)\to \R$ by
\eq{
w_{\varepsilon}(r)=\begin{cases}
\varepsilon, & 0\leq r\leq 1,\\
(n-q)\log r+\varepsilon r^{-q}, & r> 1,
\end{cases}
}
and set $d\mu_{\varepsilon}(x)=e^{-w_{\varepsilon}(\abs{x})}\,dx$. Then $\psi_{\varepsilon}(s)=w_{\varepsilon}(e^s)$ is continuous on $\R$, with
\eq{
\psi_{\varepsilon}(s)=\begin{cases}
\varepsilon, & s\leq 0,\\
(n-q)s+\varepsilon e^{-qs}, & s> 0,
\end{cases}
\quad
\psi_{\varepsilon}'(s)=\begin{cases}
0, & s< 0,\\
n-q-\varepsilon qe^{-qs}, & s> 0.
\end{cases}
}
Since $\psi_{\varepsilon}''(s)=\varepsilon q^2e^{-qs}\geq 0$ and $\psi_{\varepsilon}'(s)\geq n-q-\varepsilon q\geq 0$ for $s> 0$, the derivative $\psi_{\varepsilon}'$ is nonnegative and nondecreasing on $\R\setminus\{0\}$. Hence $\psi_{\varepsilon}$ is nondecreasing and convex on $\R$, and $w_{\varepsilon}$ is nondecreasing on $[0,\infty)$. By \cite[Thm. 5]{CR23},
\eq{
\label{eq:appendix-radial-measure}
\mu_{\varepsilon}(K_t)^{\frac{1}{n}}\geq (1-t)\mu_{\varepsilon}(K_0)^{\frac{1}{n}}+t\mu_{\varepsilon}(K_1)^{\frac{1}{n}}.
}

For each $K\in\{K_0,K_1,K_t\}$, splitting $K=B\cup(K\setminus B)$ yields
\eq{
\mu_0(K)=\abs{B}+\int_{K\setminus B}\abs{x}^{q-n}\,dx=\frac{n}{q}\widetilde{V}_q(K)+\int_B(1-\abs{x}^{q-n})\,dx,
}
where the second equality follows from \eqref{eq:dual-vol}. In particular, $\mu_0(K_0)=\mu_0(K_1)=\mu_0(K_t)$, and equality holds in \eqref{eq:appendix-radial-measure} at $\varepsilon=0$. Since $\abs{\partial_{\varepsilon}e^{-w_{\varepsilon}(\abs{x})}}\leq 1$, we may differentiate under the integral sign to find
\eq{
\left.\frac{d}{d\varepsilon}\mu_{\varepsilon}(K)\right|_{\varepsilon=0^{+}}=-\abs{B}-\int_{K\setminus B}\abs{x}^{-n}\,dx=-\abs{B}-\int_{\Sn}\log\rho_K\,d\sigma,
}
where the last equality follows by integrating in polar coordinates from $r=1$ to $r=\rho_K(\omega)$. Differentiating \eqref{eq:appendix-radial-measure} from the right at $\varepsilon=0$ yields
\eq{
\label{eq:appendix-log-radial}
\int_{\Sn}\log\rho_{K_t}\,d\sigma\leq (1-t)\int_{\Sn}\log\rho_{K_0}\,d\sigma+t\int_{\Sn}\log\rho_{K_1}\,d\sigma.
}

For each $\omega\in\Sn$, the point $\bigl((1-t)\rho_{K_0}(\omega)+t\rho_{K_1}(\omega)\bigr)\omega$ lies in $K_t$. Hence on $\Sn$,
\eq{
\log\rho_{K_t}\geq \log\bigl((1-t)\rho_{K_0}+t\rho_{K_1}\bigr)\geq (1-t)\log\rho_{K_0}+t\log\rho_{K_1}.
}
The second inequality is strict wherever $\rho_{K_0}\neq \rho_{K_1}$. Comparing with \eqref{eq:appendix-log-radial} forces $\rho_{K_0}=\rho_{K_1}$ on $\Sn$, and thus $K_0=K_1$. Undoing the rescaling, we obtain $K_1=rK_0$ for some $r> 0$. Conversely, equality holds whenever $K_1=rK_0$ for some $r> 0$.
\end{proof}

\section*{Acknowledgment}
This work was supported by the National Key Research and Development Program of China (Grant No. 2021YFA1001800) and NSFC grant 12671060.

\section*{AI disclosure}
The author used AI tools during the development of this paper.

\bigskip
\begingroup
\footnotesize
\noindent
\begin{minipage}[t]{0.40\textwidth}
\textsc{School of Mathematical\\ Sciences, Beihang University,\\ Beijing 100191, China}\\
\href{mailto:huyingxiang@buaa.edu.cn}{\texttt{huyingxiang@buaa.edu.cn}}
\end{minipage}
\endgroup


\begin{thebibliography}{LWZ26b}
\small
\raggedright
\setlength{\itemsep}{0.25\baselineskip}

\bibitem[Bor75]{Bor75}
C. Borell, \textit{Convex set functions in $d$-space}, Period. Math. Hungar. \textbf{6} (1975), 111--136, \href{https://doi.org/10.1007/BF02018814}{doi:10.1007/BF02018814}.

\bibitem[BL76]{BL}
H. J. Brascamp, E. H. Lieb, \textit{On extensions of the Brunn--Minkowski and Pr\'ekopa--Leindler theorems, including inequalities for log concave functions, and with an application to the diffusion equation}, J. Funct. Anal. \textbf{22} (1976), 366--389, \href{https://doi.org/10.1016/0022-1236(76)90004-5}{doi:10.1016/0022-1236(76)90004-5}.

\bibitem[CG02]{CG02}
S. Campi, P. Gronchi, \textit{The $L^p$-Busemann--Petty centroid inequality}, Adv. Math. \textbf{167} (2002), 128--141, \href{https://doi.org/10.1006/aima.2001.2036}{doi:10.1006/aima.2001.2036}.

\bibitem[CR23]{CR23}
D. Cordero-Erausquin, L. Rotem, \textit{Improved log-concavity for rotationally invariant measures of symmetric convex sets}, Ann. Probab. \textbf{51} (2023), 987--1003, \href{https://doi.org/10.1214/22-AOP1604}{doi:10.1214/22-AOP1604}.

\bibitem[Dub77]{Dub77}
S. Dubuc, \textit{Crit\`eres de convexit\'e et in\'egalit\'es int\'egrales}, Ann. Inst. Fourier (Grenoble) \textbf{27} (1977), no. 1, 135--165, \href{https://doi.org/10.5802/aif.645}{doi:10.5802/aif.645}.

\bibitem[Had56]{Had56}
H. Hadwiger, \textit{Konkave Eik\"orperfunktionale und h\"ohere Tr\"agheitsmomente}, Comment. Math. Helv. \textbf{30} (1956), 285--296, \href{https://doi.org/10.1007/BF02564348}{doi:10.1007/BF02564348}.

\bibitem[HI26]{HI}
Y. Hu, M. N. Ivaki, \textit{Weighted centro-affine Poincar\'e inequalities}, Adv. Math. \textbf{507} (2026), article 111387, \href{https://doi.org/10.1016/j.aim.2026.111387}{doi:10.1016/j.aim.2026.111387}, \href{https://arxiv.org/abs/2606.04774v3}{arXiv:2606.04774v3}.

\bibitem[HLYZ16]{HLYZ}
Y. Huang, E. Lutwak, D. Yang, G. Zhang, \textit{Geometric measures in the dual Brunn--Minkowski theory and their associated Minkowski problems}, Acta Math. \textbf{216} (2016), 325--388, \href{https://doi.org/10.1007/s11511-016-0140-6}{doi:10.1007/s11511-016-0140-6}.

\bibitem[KL21]{KL21}
A. V. Kolesnikov, G. V. Livshyts, \textit{On the Gardner--Zvavitch conjecture: symmetry in inequalities of Brunn--Minkowski type}, Adv. Math. \textbf{384} (2021), article 107689, \href{https://doi.org/10.1016/j.aim.2021.107689}{doi:10.1016/j.aim.2021.107689}.

\bibitem[KM18]{KM18}
A. V. Kolesnikov, E. Milman, \textit{Poincar\'e and Brunn--Minkowski inequalities on the boundary of weighted Riemannian manifolds}, Amer. J. Math. \textbf{140} (2018), 1147--1185, \href{https://doi.org/10.1353/ajm.2018.0027}{doi:10.1353/ajm.2018.0027}.

\bibitem[KM22]{KM}
A. V. Kolesnikov, E. Milman, \textit{Local $L^p$-Brunn--Minkowski inequalities for $p< 1$}, Mem. Amer. Math. Soc. \textbf{277} (2022), no. 1360, v+78 pp., \href{https://doi.org/10.1090/memo/1360}{doi:10.1090/memo/1360}.

\bibitem[LSW20]{LSW20}
Q.-R. Li, W. Sheng, X.-J. Wang, \textit{Flow by Gauss curvature to the Aleksandrov and dual Minkowski problems}, J. Eur. Math. Soc. \textbf{22} (2020), 893--923, \href{https://doi.org/10.4171/JEMS/936}{doi:10.4171/JEMS/936}.

\bibitem[LWZ26a]{LWZ26}
H. Li, Y. Wan, Y. Zhang, \textit{On the Brunn--Minkowski inequality for $q$-th dual quermassintegrals with $q>n$}, preprint, 2026, \href{https://arxiv.org/abs/2608.03949}{arXiv:2608.03949}.

\bibitem[LWZ26b]{LWZ}
H. Li, Y. Wan, Y. Zhang, \textit{Brunn--Minkowski inequalities for chord integrals}, preprint, 2026, \href{https://arxiv.org/abs/2611.34385v2}{arXiv:2611.34385v2}.

\bibitem[Lut75]{Lut75}
E. Lutwak, \textit{Dual mixed volumes}, Pacific J. Math. \textbf{58} (1975), 531--538, \href{https://doi.org/10.2140/pjm.1975.58.531}{doi:10.2140/pjm.1975.58.531}.

\bibitem[Mil25]{Mil25}
E. Milman, \textit{Centro-affine differential geometry and the log-Minkowski problem}, J. Eur. Math. Soc. \textbf{27} (2025), 709--772, \href{https://doi.org/10.4171/JEMS/1386}{doi:10.4171/JEMS/1386}.

\bibitem[SZ25]{SZ}
S. Sadovsky, G. Zhang, \textit{Brunn--Minkowski and reverse isoperimetric inequalities for dual quermassintegrals}, Adv. Math. \textbf{480} (2025), article 110456, \href{https://doi.org/10.1016/j.aim.2025.110456}{doi:10.1016/j.aim.2025.110456}, \href{https://arxiv.org/abs/2505.23748}{arXiv:2505.23748}.

\bibitem[Tao26]{Tao26}
J. Tao, \textit{On the $L_p$ Brunn--Minkowski inequality for planar dual quermassintegrals}, preprint, 2026, \href{https://arxiv.org/abs/2610.09636}{arXiv:2610.09636}.

\bibitem[XZ22]{XZ22}
D. Xi, Z. Zhang, \textit{The $L_p$ Brunn--Minkowski inequalities for dual quermassintegrals}, Proc. Amer. Math. Soc. \textbf{150} (2022), 3075--3086, \href{https://doi.org/10.1090/proc/15952}{doi:10.1090/proc/15952}.

\end{thebibliography}
\end{document}